\documentclass[11pt,a4paper]{article}
\usepackage[margin=28mm]{geometry}
\usepackage{amsmath,amssymb,amsthm,tikz,microtype}
\usepackage[authoryear,round]{natbib}
\usepackage[hidelinks]{hyperref}
\numberwithin{equation}{section}
\theoremstyle{plain}

\newtheorem{proposition}{Proposition}[section]
\newtheorem{theorem}{Theorem}[section]
\newtheorem{remark}{Remark}[section]
\newtheorem{lemma}{Lemma}[section]
\newtheorem{corollary}{Corollary}[section]
\newtheorem{example}{Example}[section]

\title{Well-Posedness and Energy Decay of Clamped Plates with Intermittent Localized Nonlinear Damping}
\author{M'hamed Kouidri$^{1}$ \quad Belgacem Tikialine$^{2,*}$ \quad Abdelkarim Kelleche$^{3}$}
\date{}
\begin{document}
\maketitle
\vspace{-2em}
\begin{center}\small
$^1$ Laboratory of Analysis and Control of PDEs,\\
Djillali Liabes University, Sidi Bel Abbes, Algeria\\[4pt]
$^2$ Department of Mathematics and Computer Science, Faculty of Exact Sciences,\\
Smart Grids and Renewable Energies Laboratory,\\
University of Tahri Mohamed, Bechar, Algeria\\[4pt]
$^3$ Djilali Bounaama University of Khemis Miliana, Algeria\\[5pt]
$^*$ Corresponding author: \href{mailto:tikialine.belgacem@univ-bechar.dz}{tikialine.belgacem@univ-bechar.dz}
\end{center}
\begin{abstract}
We study a clamped plate equation with localized nonlinear damping and a bounded nonnegative time-dependent coefficient. Global existence and uniqueness are established for continuous monotone feedback of at most linear growth. Higher regularity is obtained for time coefficients of locally bounded variation. Using multiplier estimates, compactness and convexity arguments, we prove general energy decay under a boundary collar condition in the autonomous case. Under conservative observability, decay estimates are derived for intermittent damping with nonperiodic activation, unbounded gaps and vanishing amplitudes. For fixed-length pulses, a necessary and sufficient condition for energy convergence is obtained. Exponential and polynomial estimates follow as particular cases.
\end{abstract}
\section{Introduction}
The spatial distribution of dissipation is particularly important in the study of elastic plates: a damping force may act only on a restricted part of the plate, whereas the energy includes the motion and bending of the entire structure. This distinction leads to a mathematical question concerning the transfer of energy from the undamped region to the region where dissipation is effective.

Several related plate models illustrate the role of the damping mechanism. Vasconcellos and Teixeira \citeyearpar{VT} investigated the clamped nonlinear plate problem
\[
 u_{tt}+\Delta^2u-\varphi(\|\nabla u\|_2^2)\Delta u+g(u_t)=0,
 \qquad u=\partial_\nu u=0\quad\text{on }S.
\]
Their analysis established global existence, uniqueness and polynomial energy decay under their assumptions. The damping in that equation is distributed throughout the domain. In contrast, Tebou \citeyearpar{T2} considered a hinged plate with a locally acting nonlinear dissipation involving the Laplacian, and obtained exponential and polynomial estimates by combining multipliers with a perturbed energy. In a subsequent study \citeyearpar{Tebou2012}, he investigated the clamped Euler--Bernoulli model with a localized dissipation of the form
\[
 u_{tt}+\Delta^2u-\operatorname{div}(a(x)|\nabla u_t|^{p-2}\nabla u_t)=0,
 \qquad u=\partial_\nu u=0\quad\text{on }S.
\]
The gradient of the velocity, rather than the velocity itself, enters this feedback. Existence, regularity and exponential or polynomial decay were obtained under the conditions of that work.

Al-Gharabli and Al-Mahdi \citeyearpar{AGAM} studied a different balance between damping and a source, namely
\[
 u_{tt}+\Delta^2u+\alpha(t)g(u_t)=u|u|^\beta.
\]
They established global existence through the potential well method and derived general decay estimates. The autonomous problem below has no source term; its subsequent extension allows time-dependent damping. For general nonlinear feedback, convexity-based energy estimates were developed in \citep{AB2005}. Observability offers a complementary approach to local dissipation \citep{AA2011}; related continuous and discrete plate models are discussed in \citep{APT2017}. The convexity method of Martinez \citeyearpar{Martinez} and the multiplier framework of Komornik \citeyearpar{KOM} motivate the analysis of this setting.

We consider the following initial-boundary value problem, in which the damping acts directly on the velocity:
\begin{equation}\label{P}
		\left\{
		\begin{aligned}
			& y_{tt} + \Delta^2 y + a(x) g(y_t) =0,
			\  &(x,t)\in \Omega \times (0,\infty)&
			\\&y=\frac{\partial y}{\partial\nu}=0, \  &(x,t)\in S \times (0,\infty)& \\
			&y(x,0)=y^{0}(x), \, \,\, y_{t}(x,0)=y^{1}(x),\   &x\in \Omega.& \\
		\end{aligned}
		\right.
\end{equation}
We also study the nonautonomous clamped plate equation
\begin{equation}\label{eq:timeplate}
 y_{tt}+\Delta^2 y+\alpha(t)a(x)g(y_t)=0.
\end{equation}
The boundary and initial conditions are those of \eqref{P}. The autonomous case corresponds to $\alpha(t)=1$.
Here $\Omega\subset\mathbb R^n$ is bounded, $S=\partial\Omega$, and $\nu$ denotes the outward unit normal. Pazoto, Coelho and Char\~ao \citeyearpar{PCC2004} established algebraic decay for plates with localized nonlinear dissipation. Alabau-Boussouira \citeyearpar{AB2006} developed multiplier and nonlinear integral inequalities for Petrowsky equations, while Alabau-Boussouira, Privat and Tr\'elat \citeyearpar{APT2017} treated velocity-damped plates within an observability and convexity framework. General decay has also been studied for viscoelastic equations by Messaoudi \citeyearpar{Messaoudi2008} and Tatar \citeyearpar{Tatar2008,Tatar2011}, and for a viscoelastic plate with logarithmic nonlinearity by Al-Gharabli, Guesmia and Messaoudi \citeyearpar{AGGM2019}. These memory models provide related examples of decay beyond the classical exponential and polynomial regimes. Kelleche and Tatar \citeyearpar{KT2017} studied existence and exponential stabilization for a moving string with distributed boundary delay.

Related stabilization results for moving elastic structures include the adaptive boundary feedback studied by \citet{TKT2021}, who obtained exponential stabilization of an axially moving string subject to boundary disturbances using nonlinear semigroup theory. For an axially moving viscoelastic beam with logarithmic source terms, \citet{TKT2022} derived general energy decay by multiplier techniques. More recently, \citet{TKHA2026} established global strong solvability and energy decay for a second-order equation with memory and weak nonlinear damping, while \citet{MKHAT2026} investigated general energy decay for a thermoelastic system with memory and logarithmic boundary damping. These works concern related dissipation mechanisms; the present analysis focuses instead on spatially localized velocity feedback and its temporal activation in a clamped plate.

In the present work, we establish well-posedness for continuous monotone feedback with linear upper growth and use time differences to obtain regularity without differentiating the feedback. We derive energy estimates for the autonomous plate under a boundary collar condition and investigate the dependence of decay on the activation schedule in the nonautonomous problem. In particular, we consider nonperiodic activation, unbounded inactive intervals and vanishing activation amplitudes under conservative observability.

The paper is organized as follows. Section 2 introduces the assumptions, functional setting and energy. Section 3 establishes global existence, uniqueness and regularity for the autonomous and nonautonomous problems. Section 4 is devoted to energy decay, including autonomous damping, intermittent activation and vanishing damping amplitudes. Section 5 summarizes the results.

\section{Preliminaries}
\subsection{Geometry of the damping region}\label{sec:geometry}
Let $\Omega\subset\mathbb R^n$ be a bounded connected domain with boundary $S=\partial\Omega$ of class $C^4$. Fix $x_0\in\mathbb R^n$ and set $m(x)=x-x_0$. Define
\[
 S_1=S(x_0)=\{x\in S:m(x)\cdot\nu(x)>0\},\qquad S_0=S\setminus S_1.
\]
Assume the geometric condition (GC): there is a relatively open neighborhood $U$ of $\overline{S_1}$ in $\overline\Omega$, with $\omega=U\cap\Omega$. Choose $\delta>0$ sufficiently small that the closed collar of width $3\delta$ in $\overline\Omega$ is contained in $U$. Set
\[
 A_j=\{x\in\Omega:d(x,S_1)<(j+1)\delta\},\quad j=0,1,
 \qquad A_0\subset A_1\subset\omega,
\]
where $d(x,S_1)=\inf_{z\in S_1}|x-z|$. Choose $\phi\in C_c^\infty(\mathbb R^n)$ with $0\le\phi\le1$, equal to zero on $A_0$ and one on $\{x\in\overline\Omega:d(x,S_1)\ge2\delta\}$. Such a cutoff exists because the distance sublevel set of width $\delta$ and the superlevel set of width $2\delta$ are separated by a positive distance. For $h=\phi m$, continuity gives $h\cdot\nu=0$ on $S_1$, while $h\cdot\nu\le0$ on $S_0$. Thus $h\cdot\nu\le0$ on $S$.

\begin{figure}[htbp]
\centering
\begin{tikzpicture}[scale=1.25]
\begin{scope}
\clip (0,0) circle (1);
\draw[gray!20,line width=30pt] (240:1) arc (240:480:1);
\draw[gray!45,line width=20pt] (240:1) arc (240:480:1);
\draw[gray!70,line width=10pt] (240:1) arc (240:480:1);
\end{scope}
\draw (0,0) circle (1);
\draw[very thick] (240:1) arc (240:480:1);
\draw[dashed] (-2,0)--(120:1) (-2,0)--(240:1);
\fill (-2,0) circle (1.3pt) node[left] {$x_0$};
\node at (0,0) {$\phi=1$};
\node at (-1.05,0) [left] {$S_0$};
\node at (0.75,0.88) [above right] {$S_1$};
\node[anchor=west] at (1.25,0.4) {$A_0:\ \phi=0$};
\node[anchor=west] at (1.25,0) {$A_1\setminus A_0:\ 0\le\phi\le1$};
\node[anchor=west] at (1.25,-0.4) {$\omega\setminus A_1$};
\draw[gray!70,line width=3pt] (1.08,0.4)--(1.2,0.4);
\draw[gray!45,line width=3pt] (1.08,0)--(1.2,0);
\draw[gray!20,line width=3pt] (1.08,-0.4)--(1.2,-0.4);
\end{tikzpicture}
\caption{Illustrative collar geometry for a disk. The shaded widths represent distance neighborhoods of the positive boundary arc, not exact prescribed widths. The transition and outer collar are shown separately.}
\par\smallskip\noindent\footnotesize Alt text: Disk with an exterior point $x_0$, tangent lines, and three shaded interior collars along the positive boundary arc $S_1$. The inner collar has $\phi=0$, the transition collar has $0\leq\phi\leq1$, and the interior has $\phi=1$.
\end{figure}
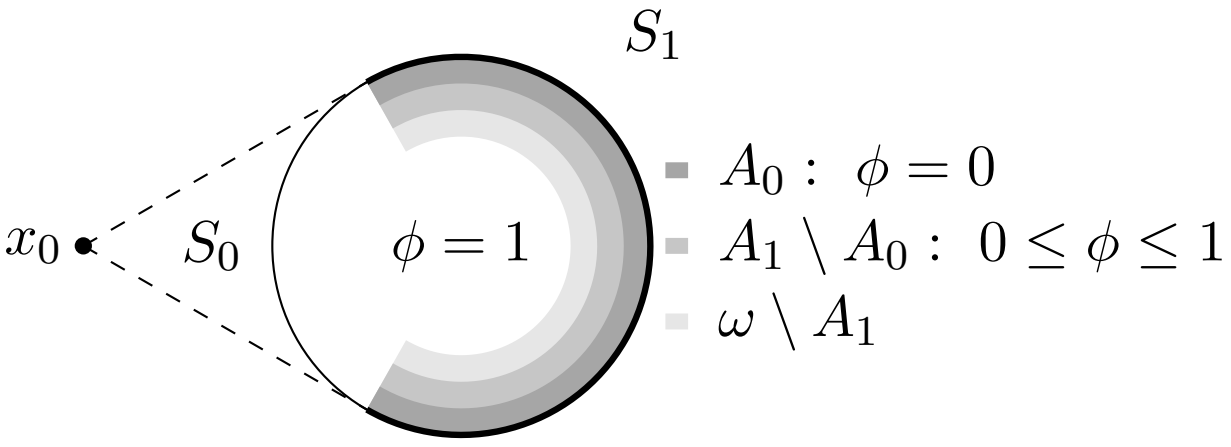

\subsection{Hypotheses}
\noindent\textbf{(H1)} Assume $a\in L^\infty(\Omega)$, $a\ge0$ almost everywhere in $\Omega$, and $a\ge a_0>0$ almost everywhere in $\omega$.

\noindent\textbf{(H2)} Assume $g\in C(\mathbb R)$ is nondecreasing, $g(0)=0$, and there exist $\delta_1,\delta_2,\varepsilon_1>0$ such that
\begin{equation}\label{v1}
\delta_1|z|\le |g(z)|\le\delta_2|z|,\qquad |z|\ge\varepsilon_1.
\end{equation}
In addition assume $|g(z)|\le C_0|z|$ for $|z|\le\varepsilon_1$. Together with \eqref{v1}, this gives $|g(z)|\le C_g|z|$ for every $z\in\mathbb R$, with $C_g=\max\{C_0,\delta_2\}$. No Lipschitz condition on differences of feedback values is imposed.

\noindent\textbf{(H3)} Assume $G:[0,\infty)\to[0,\infty)$ is strictly increasing, unbounded and convex, of class $C^1([0,\infty))\cap C^2((0,\infty))$, with $G(0)=0$. Assume either that $G$ is linear on $[0,\varepsilon_1]$, or that $G'(0)=0$ and $G''>0$ on $(0,\varepsilon_1]$. For almost every $x\in\Omega$ and every $|z|\le\varepsilon_1$, require
\begin{equation}\label{v2}
 a(x)(z^2+g(z)^2)\le G^{-1}(a(x)zg(z)).
\end{equation}
The convex conjugate is $G^*(s)=\sup_{r\ge0}(sr-G(r))$. For $r>0$, convexity gives
\begin{equation}\label{k1}
 G^*(G'(r))=rG'(r)-G(r).
\end{equation}
The generalized Young inequality reads
\begin{equation}\label{k2}
 AB\le G^*(A)+G(B),\qquad A,B\ge0.
\end{equation}
\begin{example}
For $g(z)=z$, take $G(r)=r/2$. For $p>1$, another admissible feedback is
\[
 g(z)=\begin{cases}|z|^{p-1}z,& |z|\le1,\\ pz-(p-1),&z>1,\\ pz+(p-1),&z<-1.\end{cases}
\]
It is nondecreasing and $C^1$, with linear growth at infinity. With $q=(p+1)/2$, $G(r)=cr^q$ and $0<c\le 2^{-q}\|a\|_\infty^{1-q}$, condition \eqref{v2} follows from $z^2+g(z)^2\le2z^2$ for $|z|\le1$ and $G(2a(x)z^2)\le a(x)|z|^{p+1}$.
\end{example}

\begin{example}[Continuous feedback with a corner]
Let $g(z)=z$ for $|z|\le1$, $g(z)=2z-1$ for $z>1$, and $g(z)=2z+1$ for $z<-1$. This feedback is continuous, nondecreasing and satisfies $|z|\le |g(z)|\le2|z|$; it is not differentiable at $\pm1$. For $\varepsilon_1=1$ and $G(r)=r/2$, (H3) holds with equality on the required range. This example shows that the assumptions do not require differentiability.
\end{example}

\begin{example}[Feedback not locally Lipschitz]
Fix $0<\alpha<1$ and define the odd extension of
\[
 g(s)=s+\min\{(s-1)_+^\alpha,1\},\qquad s\ge0,
\]
where $r_+=\max\{r,0\}$. This is continuous and nondecreasing on the real line. For $s\ge0$ one has $s\le g(s)\le2s$, and the corresponding absolute-value inequalities follow by oddness. With $\varepsilon_1=1$ and $G(r)=r/2$, (H3) holds because $g(s)=s$ on $[-1,1]$. However, for $0<h<1$,
\[
 \frac{g(1+h)-g(1)}{h}=1+h^{\alpha-1}\longrightarrow+\infty.
\]
Thus the hypotheses permit feedbacks that are not even locally Lipschitz. The well-posedness, regularity and exponential decay results apply to this example. 
\end{example}

\subsection{Energy}\label{sec:energy}
For energy solutions define
\begin{equation}\label{E1}
 E(t)=\tfrac12\big(\|y_t(t)\|_{L^2(\Omega)}^2+\|\Delta y(t)\|_{L^2(\Omega)}^2\big).
\end{equation}
Multiplying \eqref{P} by $y_t$ and integrating by parts twice, using the clamped boundary conditions, yields
\begin{equation}\label{E1k}
 E'(t)=-\int_\Omega a(x)y_tg(y_t)\,dx\le0.
\end{equation}
Consequently,\[ E(t)+\int_0^t\int_\Omega a(x)y_t(x,s)g(y_t(x,s))\,dx\,ds=E(0). \] Extension to energy solutions is justified in the proof of Theorem \ref{TH1}.

\section{Existence and uniqueness}
Throughout, write $V=H_0^2(\Omega)$, $H=L^2(\Omega)$ and $\mathcal H=V\times H$.
\subsection{Autonomous problem}
\begin{theorem}\label{TH1}
Assume $a\in L^\infty(\Omega)$, $a\ge0$ almost everywhere, and (H2). For every $(y^0,y^1)\in H_0^2(\Omega)\times L^2(\Omega)$, problem \eqref{P} has a unique energy solution
\[
y\in C([0,\infty);H_0^2(\Omega))\cap C^1([0,\infty);L^2(\Omega)).
\]
It satisfies the equation in $(H_0^2(\Omega))'$ in the distributional sense in time and the integrated energy identity of Section \ref{sec:energy}. The solution map is contractive in the energy norm. Neither (H3) nor the geometric condition is needed.
\end{theorem}
\begin{proof}
Write $V=H_0^2(\Omega)$, $H=L^2(\Omega)$ and $\mathcal H=V\times H$, endowed with the inner product
\[
((u,v),(p,q))_{\mathcal H}=(\Delta u,\Delta p)_H+(v,q)_H.
\]
The norm $\|\Delta u\|_H$ is equivalent to the usual norm of $V$. Define $A:V\to V'$ by $\langle Au,w\rangle=(\Delta u,\Delta w)_H$. Its realization in $H$ has domain $D(A_H)=H^4(\Omega)\cap V$ by clamped elliptic regularity. Define $B:H\to H$ by $Bv=a g(v)$. The growth estimate in (H2) gives $\|Bv\|_H\le \|a\|_\infty C_g\|v\|_H$. The map $B$ is continuous: if $v_j\to v$ in $H$, every subsequence admits a further subsequence converging almost everywhere and dominated in absolute value by a single $H$ function (choose summable $H$ errors). Continuity of $g$ and dominated convergence then yield $Bv_j\to Bv$ in $H$. Also $(Bv-Bw,v-w)_H\ge0$.

Define the nonlinear operator
\[
\mathcal A(u,v)=(-v,Au+Bv),\qquad
D(\mathcal A)=D(A_H)\times V.
\]
The domain is dense in $\mathcal H$. For $U=(u,v)$ and $\widetilde U=(\tilde u,\tilde v)$ in this domain, the two elastic terms cancel by the definition of $A$:
\[
(\mathcal AU-\mathcal A\widetilde U,U-\widetilde U)_{\mathcal H}
=(Bv-B\tilde v,v-\tilde v)_H\ge0.
\]
Thus $\mathcal A$ is monotone. To prove maximality, let $(f_1,f_2)\in\mathcal H$ and solve $(I+\mathcal A)(u,v)=(f_1,f_2)$. Substituting $u=f_1+v$ gives in $V'$
\[
v+Av+Bv=f_2-Af_1.
\]
The operator on the left is hemicontinuous, bounded on bounded subsets of $V$, and strongly monotone, since
\[
\langle (I+A+B)v-(I+A+B)w,v-w\rangle
\ge \|v-w\|_H^2+\|\Delta(v-w)\|_H^2.
\]
It is coercive because $B0=0$. The Browder--Minty theorem gives a unique $v\in V$. Then $u=f_1+v\in V$ and $Au=f_2-v-Bv\in H$, so $u\in D(A_H)$. This proves surjectivity and maximal monotonicity.

The nonlinear contraction semigroup theorem gives a unique global semigroup solution $U(t)=(y(t),v(t))\in C([0,\infty);\mathcal H)$. For domain data it is locally Lipschitz in $\mathcal H$, satisfies $U'+\mathcal AU=0$ almost everywhere, and $v=y_t$. For general data choose domain data converging in $\mathcal H$. Contractivity yields uniform convergence of the corresponding trajectories on every finite interval. The identities $y_j(t)=y_j(0)+\int_0^t v_j(s)\,ds$ pass to the limit in $H$. Continuity of $B$ and uniform convergence of $v_j$ imply uniform convergence of $Bv_j$ on each compact time interval (by continuity on the compact limiting trajectory). Passing to the limit in the distributional equation gives $y_{tt}+Ay+B y_t=0$ in $V'$.

For domain solutions the chain rule in $\mathcal H$ yields $E'=- (Bv,v)_H$ almost everywhere. The integrated identity passes to general energy solutions by the same uniform convergence. Finally, uniqueness in the stated energy class follows from the difference energy identity: for two solutions the difference solves the linear forced plate equation with continuous $H$ forcing $-(Bv-B\tilde v)$. Projecting onto the first $N$ clamped biharmonic eigenfunctions, applying the finite-dimensional energy identity and passing to the limit in $C([0,T];\mathcal H)$ gives
\[
\tfrac12\|U(t)-\widetilde U(t)\|_{\mathcal H}^2
+\int_0^t(Bv-B\tilde v,v-\tilde v)_H\,ds
=\tfrac12\|U(0)-\widetilde U(0)\|_{\mathcal H}^2.
\]
Monotonicity proves uniqueness and contractivity. 

\end{proof}
\subsection{Nonautonomous problem}
\begin{theorem}[Nonautonomous energy well-posedness]\label{th:nonautonomous}
Assume (H2), $a\in L^\infty(\Omega)$, $a\ge0$, and $\alpha\in L^\infty(0,\infty)$, $\alpha\ge0$. For every energy datum, equation \eqref{eq:timeplate} has a unique global energy solution in $C([0,\infty);V)\cap C^1([0,\infty);H)$. It satisfies the integrated energy identity and its solution map is contractive. No time regularity of $\alpha$ or local Lipschitz condition on $g$ is required.
\end{theorem}
\begin{proof}
Let $S(t)$ be the conservative unitary group on $\mathcal H=V\times H$. Approximate $g$ by its scalar Yosida regularization $g_\lambda=g\circ(I+\lambda g)^{-1}$, $\lambda>0$. This is monotone, globally Lipschitz, and vanishes at zero. Since the resolvent preserves sign and decreases absolute value, $|g_\lambda(r)|\le C_g|r|$. Also $g_\lambda(r)\to g(r)$ for each $r$. The integral equation with group $S(t)$ and perturbation $(0,-\alpha(t)a g_\lambda(v))$ has a unique global continuous energy solution $U_\lambda=(y_\lambda,v_\lambda)$ by contraction on short time intervals and iteration. The forced linear energy identity gives $\|U_\lambda(t)\|_{\mathcal H}\le\|U(0)\|_{\mathcal H}$.

For two parameters $\lambda,\mu$, put $p=g_\lambda(v_\lambda)$ and $q=g_\mu(v_\mu)$. Monotonicity of $g$ gives pointwise
\[
(p-q)(v_\lambda-v_\mu)\ge(p-q)(\lambda p-\mu q)
\ge-(\lambda+\mu)(p^2+q^2).
\]
The forced energy identity for the difference, with identical initial data, therefore yields on $[0,T]$
\[
\sup_{0\le t\le T}\|U_\lambda(t)-U_\mu(t)\|_{\mathcal H}^2
\le 4T\|\alpha\|_\infty\|a\|_\infty C_g^2
(\lambda+\mu)\|U(0)\|_{\mathcal H}^2.
\]
Thus the family converges in $C([0,T];\mathcal H)$ to $U=(y,v)$. In space-time $v_\lambda\to v$ in $L^2$, while $v_\lambda-\lambda g_\lambda(v_\lambda)\to v$ in $L^2$. The continuous Nemytskii map induced by $g$, with its linear growth, is continuous on $L^2$ (by the subsequence dominated convergence argument used in Theorem \ref{TH1}). Consequently $g_\lambda(v_\lambda)\to g(v)$ in $L^2((0,T)\times\Omega)$. Passing to the limit in the integral equation proves existence, with $v=y_t$. Passing to the limit in the integrated energy identity is justified by strong $L^2$ convergence of both factors. For arbitrary two solutions the forced energy identity for their difference and monotonicity give contraction and uniqueness. Since $T$ was arbitrary, the solution is global.
\end{proof}
\begin{remark}
The following regularity result uses the additional bounded variation assumption on $\alpha$.
\end{remark}

\subsection{Regularity for autonomous damping}
\begin{theorem}\label{TH3}
Under the assumptions of Theorem \ref{TH1}, if $(y^0,y^1)\in (H^4(\Omega)\cap H_0^2(\Omega))\times H_0^2(\Omega)$, the energy solution satisfies
\[
y\in L^\infty(0,\infty;H^4(\Omega)\cap H_0^2(\Omega)),
\quad y_t\in L^\infty(0,\infty;H_0^2(\Omega)),
\]
\[
y_{tt}\in L^\infty(0,\infty;L^2(\Omega)).
\]
The equation holds in $L^2(\Omega)$ for almost every time.
\end{theorem}

\begin{proof}
We use the Faedo--Galerkin method and the linear growth estimate. Let $w_j$ be an orthonormal eigenbasis of $A_H$ with eigenvalues $\lambda_j>0$, and $P_m$ the orthogonal projection onto $V_m=\operatorname{span}\{w_1,\ldots,w_m\}$. Solve
\[
y_m''+A_H y_m+P_m B(y_m')=0,\quad
 y_m(0)=P_m y^0,\quad y_m'(0)=P_m y^1.
\]
Existence in finite dimensions follows from continuity of the vector field (Peano's theorem); uniqueness follows from the difference energy estimate. Testing with $y_m'$ gives
\[
E_m(t)+\int_0^t(B(y_m'),y_m')_H\,ds=E_m(0)\le E(0).
\]
This bounds the finite-dimensional state on its maximal interval and gives global continuation. Spectral convergence gives $P_m y^0\to y^0$ in $D(A_H)$ and $P_m y^1\to y^1$ in $V$. In particular,
\[
\|y_m''(0)\|_H\le \|A_H y^0\|_H+\|a\|_\infty C_g\|y^1\|_H.
\]
For $\xi>0$, subtract the equations at $t+\xi$ and $t$ and test by $y_m'(t+\xi)-y_m'(t)$. Monotonicity gives
\begin{align*}
&\|y_m'(t+\xi)-y_m'(t)\|_H^2+\|\Delta(y_m(t+\xi)-y_m(t))\|_H^2\\
&\qquad\le \|y_m'(\xi)-y_m'(0)\|_H^2+\|\Delta(y_m(\xi)-y_m(0))\|_H^2.
\end{align*}
Divide by $\xi^2$ and let $\xi\downarrow0$. The finite-dimensional solutions are twice continuously differentiable, so
\[
\|y_m''(t)\|_H^2+\|\Delta y_m'(t)\|_H^2\le C,
\]
where $C$ is independent of $m$ and $t\ge0$. The projected equation and the growth estimate yield
\[
\|A_H y_m(t)\|_H\le\|y_m''(t)\|_H+\|a\|_\infty C_g\|y_m'(t)\|_H\le C'.
\]
Clamped elliptic regularity gives $\|y_m(t)\|_{H^4}\le C''$ uniformly in $m,t$.

On each finite interval $[0,T]$, the compact embeddings $D(A_H)\hookrightarrow V\hookrightarrow H$ and the uniform time derivative bounds imply, by Arzel\`a--Ascoli, convergence along a subsequence in $C([0,T];V)$ for $y_m$ and in $C([0,T];H)$ for $y_m'$. The bounds also give weak-star convergence in the asserted $L^\infty$ spaces. The strong convergence and continuity of $B$ give $B(y_m')\to B(y_t)$ in $C([0,T];H)$. Since $P_m\to I$ strongly on $H$, uniformly on compact subsets, $P_m B(y_m')\to B(y_t)$ in the same space. Passing to the limit in the projected equation yields $y_{tt}+A_H y+B(y_t)=0$ almost everywhere in $H$, with the prescribed initial data. Uniqueness from Theorem \ref{TH1} identifies the limit. A diagonal extraction over integer $T$, with the bounds independent of $T$, gives the asserted global regularity. 

\end{proof}
\subsection{Higher regularity for time coefficients of bounded variation}
\begin{theorem}[Regularity under bounded variation]\label{th:bv}
Under the assumptions of Theorem \ref{th:nonautonomous}, assume additionally that $\alpha\in BV_{\rm loc}([0,\infty))$ and $U_0=(y^0,y^1)\in D(\mathcal A_0)=(H^4(\Omega)\cap V)\times V$, where $\mathcal A_0(y,v)=(v,-\Delta^2y)$ is the conservative generator. For every $T>0$, the energy solution satisfies
\[
 y\in L^\infty(0,T;H^4(\Omega)\cap V),\quad
 y_t\in L^\infty(0,T;V),\quad y_{tt}\in L^\infty(0,T;H).
\]
If the total variation of $\alpha$ on $[0,\infty)$ is finite, these bounds are uniform on the whole half-line.
\end{theorem}
\begin{proof}
Write $A=\|a\|_\infty$, $B=\|\alpha\|_\infty$, and $M=A C_g\|U_0\|_{\mathcal H}$. Use the right-continuous representative of $\alpha$ (endpoint values do not affect the solution). First let $\alpha$ be a nonnegative step function with values at most $B$ and finitely many jumps on $[0,T]$. On each constant interval, with value $c$, the evolution is generated by the negative of the maximal monotone operator
\[
 \mathcal B_c(y,v)=(-v,\Delta^2y+cag(v)),\qquad D(\mathcal B_c)=D(\mathcal A_0).
\]
Maximal monotonicity follows from the resolvent argument of Theorem \ref{TH1}, replacing $a$ by $ca$. The common domain follows from linear growth of $g$ and elliptic regularity. For a contraction semigroup generated by a maximal monotone operator, a trajectory starting in its domain remains in the domain, and its speed is bounded by the norm of the generator at the initial point. Indeed contraction bounds the forward difference quotient at time $t$ by the quotient at zero; the right derivative is the negative of the minimal section of the generator, which here is single-valued. Consequently the norm of $\mathcal B_c U$ cannot increase on a constant interval, including its terminal point. At a jump from $c_-$ to $c_+$ the state is continuous and
\[
 \|\mathcal B_{c_+}U\|_{\mathcal H}
 \le \|\mathcal B_{c_-}U\|_{\mathcal H}+M|c_+-c_-|,
\]
by the energy bound. Iterating gives, almost everywhere,
\[
 \|U'(t)\|_{\mathcal H}\le \|\mathcal A_0 U_0\|_{\mathcal H}+M(B+\operatorname{Var}_{[0,T]}\alpha).
\]
Moreover $\|\mathcal A_0 U(t)\|_{\mathcal H}\le \|U'(t)\|_{\mathcal H}+BM$. These estimates are independent of the number of jumps.

For general $\alpha$ of bounded variation, choose step approximations $\alpha_k$ by sampling the right-continuous representative on partitions of mesh tending to zero. They satisfy $0\le\alpha_k\le B$, $\operatorname{Var}\alpha_k\le\operatorname{Var}\alpha$, and converge in $L^1(0,T)$ (pointwise at continuity points). Denote the corresponding solutions by $U_k$. Comparing with the energy solution $U$ for $\alpha$, the forced difference energy identity and monotonicity yield
\[
 \tfrac12\frac{d}{dt}\|U_k-U\|_{\mathcal H}^2
 \le M|\alpha_k-\alpha|\,\|U_k-U\|_{\mathcal H}.
\]
Integrating after regularizing the norm by $\sqrt{\|U_k-U\|^2+\eta^2}$ and letting $\eta\downarrow0$ gives $\sup_{[0,T]}\|U_k-U\|_{\mathcal H}\le M\|\alpha_k-\alpha\|_{L^1(0,T)}$. The uniform bounds above give weak-star compactness in $W^{1,\infty}(0,T;\mathcal H)$ in the sense of the state and its derivative, and in $L^\infty(0,T;D(\mathcal A_0))$ with the graph norm. Strong convergence in the energy space identifies both limits with $U$; distributional differentiation identifies the derivative. Elliptic regularity for the clamped biharmonic operator then gives the asserted spatial bounds. The equation holds in $H$ almost everywhere. Since the constants depend on $T$ only through the variation of $\alpha$, finite total variation gives the global assertion.
\end{proof}
\begin{remark}
For periodic on--off damping the total variation on the half-line is generally infinite. For such coefficients the regularity estimate is local in time. The energy decay results below apply to bounded measurable coefficients.
\end{remark}

\section{General decay of solutions}
\subsection{Perturbed energy and multiplier identity}
Fix $\theta=n-2$ and use the cutoff $h=\phi m$ constructed in Section \ref{sec:geometry}. For $M>0$, define
\[
 F(t)=ME(t)+2\int_\Omega y_t h\cdot\nabla y\,dx+\theta\int_\Omega y_ty\,dx.
\]
\begin{proposition}\label{prop:equiv}
For sufficiently large $M$, there are positive constants $\alpha_1,\alpha_2$ such that
\begin{equation}\label{PPE}
 \alpha_1 E(t)\le F(t)\le\alpha_2 E(t).
\end{equation}
\end{proposition}
\begin{proof}
By the Poincar\'e inequality and integration by parts, there are constants $C_s,C_p>0$ such that $\|y\|_2\le C_s\|\Delta y\|_2$ and $\|\nabla y\|_2\le C_p\|\Delta y\|_2$ for $y\in H_0^2(\Omega)$. Thus, with $B=2\|h\|_\infty C_p+|\theta|C_s$,
\[
 |F-ME|\le B\|y_t\|_2\|\Delta y\|_2\le BE.
\]
Choose $M>B$ and take $\alpha_1=M-B$, $\alpha_2=M+B$.
\end{proof}
\begin{lemma}\label{lem:identity}
For regular solutions, the following identity holds for almost every $t$:
\begin{align}\label{F1}
 F'={}&ME'+\int_S(h\cdot\nu)|\partial_{\nu\nu}y|^2\,dS
 +\int_\Omega(\theta-\operatorname{div}h)|y_t|^2\,dx\notag\\
 &+\int_\Omega(\operatorname{div}h-\theta)|\Delta y|^2\,dx
 -2\int_\Omega\Delta y\,(\Delta h\cdot\nabla y)\,dx\notag\\
 &-4\sum_{i,k=1}^n\int_\Omega\Delta y\,\partial_k h_i\,\partial_{ki}y\,dx
 -\int_\Omega a g(y_t)(2h\cdot\nabla y+\theta y)\,dx.
\end{align}
\end{lemma}
\begin{proof}
Write $w=h\cdot\nabla y$. The clamped conditions imply $\nabla y=0$ on $S$. Differentiating the zero trace of $\nabla y$ in tangential directions yields $D^2y=(\partial_{\nu\nu}y)\nu\otimes\nu$ on $S$. Consequently $w=0$, $\Delta y=\partial_{\nu\nu}y$ and $\partial_\nu w=(h\cdot\nu)\partial_{\nu\nu}y$ on $S$.
Green's identity gives
\[
 -2\int_\Omega w\Delta^2y\,dx
 =-2\int_\Omega\Delta w\Delta y\,dx
 +2\int_S(h\cdot\nu)|\partial_{\nu\nu}y|^2\,dS.
\]
The product rule yields
\[
 \Delta w=h\cdot\nabla\Delta y+\Delta h\cdot\nabla y
 +2\sum_{i,k=1}^n\partial_k h_i\partial_{ki}y.
\]
Since
\[
 -2\int_\Omega\Delta y\,h\cdot\nabla\Delta y\,dx
 =\int_\Omega\operatorname{div}h|\Delta y|^2\,dx
 -\int_S(h\cdot\nu)|\Delta y|^2\,dS,
\]
we obtain the boundary and elastic terms in \eqref{F1}. Also $2\int y_t h\cdot\nabla y_t=-\int\operatorname{div}h|y_t|^2$ and $\int y\Delta^2y=\|\Delta y\|_2^2$, with all volume integrals over $\Omega$. Differentiating $F$ and substituting the equation now gives \eqref{F1}. The regularity of Theorem \ref{TH3} suffices for these identities and the time differentiation almost everywhere.
\end{proof}
\subsection{Local remainder estimate}
\begin{lemma}\label{lem:local}
There exists $C>0$ such that
\begin{equation}\label{localrem}
 F'(t)\le ME'(t)-2E(t)+C\int_\Omega a(|y_t|^2+|g(y_t)|^2)\,dx
 +C\int_{A_1}(|D^2y|^2+|\nabla y|^2)\,dx.
\end{equation}
\end{lemma}
\begin{proof}
Outside $A_1$, $h=m$, $\operatorname{div}h=n$, $\Delta h=0$ and $\partial_k h_i=\delta_{ki}$ almost everywhere. The kinetic and elastic coefficients in \eqref{F1} there are both $-2$, since $\theta=n-2$. On $A_1$, subtract these same baseline terms and bound the resulting coefficients by their finite suprema. Using $|\Delta y|^2\le n|D^2y|^2$ and $2ab\le a^2+b^2$, the resulting remainder is bounded by
\[
 C\int_{A_1}(|y_t|^2+|D^2y|^2+|\nabla y|^2)\,dx.
\]
The boundary term is nonpositive. Moreover $A_1\subset\omega$ implies $\int_{A_1}|y_t|^2\le a_0^{-1}\int_\Omega a|y_t|^2$. By weighted Cauchy--Schwarz and Young's inequality,
\[
 \begin{aligned}
 &\left|\int_\Omega ag(y_t)(2h\cdot\nabla y+\theta y)\,dx\right|\\
 &\le \|a\|_\infty^{1/2}B\|\Delta y\|_2
 \left(\int_\Omega a|g(y_t)|^2\,dx\right)^{1/2}
 \\
 &\le \|\Delta y\|_2^2+C\int_\Omega a|g(y_t)|^2\,dx.
\end{aligned}
\]
The baseline contribution is $-4E$, and $\|\Delta y\|_2^2\le2E$. This proves \eqref{localrem}.
\end{proof}

\subsection{Integrated local elastic estimate}
Choose $\delta$ smaller if necessary so that the closure in $\overline\Omega$ of the collar of width $3\delta$ is contained in $U$. There exists $\chi\in C_c^\infty(\mathbb R^n)$, $0\le\chi\le1$, equal to one on $\overline{A_1}$ and with $\operatorname{supp}\chi\cap\overline\Omega\subset U$. No smallness of its derivatives is assumed. Define
\[
 Q(t)=\int_\Omega a(x)(|y_t|^2+|g(y_t)|^2)\,dx,
 \qquad R(t)=\|y(t)\|_{H^1(\Omega)}^2.
\]
\begin{lemma}\label{lem:integratedlocal}
For every $\eta>0$ there is $C_\eta>0$ such that, for $0\le s<t$,
\begin{align}\label{eq:integratedlocal}
 \int_s^t\int_{A_1}(|D^2y|^2+|\nabla y|^2)\,dx\,dr
 &\le C_\eta(E(s)+E(t))+\eta\int_s^t E(r)\,dr\notag\\
 &\quad+C_\eta\int_s^t (Q(r)+R(r))\,dr.
\end{align}
The constants are independent of $s,t$ and the solution.
\end{lemma}
\begin{proof}
First consider regular solutions. Since $\chi^2y\in H_0^2(\Omega)$, it is an admissible test function. The identity
$\int_\Omega\Delta u\Delta v=\int_\Omega D^2u:D^2v$ for $u,v\in H_0^2(\Omega)$ follows by density of compactly supported smooth functions and integration by parts. Here the colon denotes the Frobenius inner product. Set $q=\chi^2$ and $J(t)=\int_\Omega qyy_t\,dx$. Testing the equation gives
\begin{align*}
 \int_\Omega q|D^2y|^2\,dx
 ={}&-J'(t)+\int_\Omega q|y_t|^2\,dx
 -\int_\Omega q a g(y_t)y\,dx\\
 &-\int_\Omega D^2y:\big(yD^2q+\nabla q\otimes\nabla y
 +\nabla y\otimes\nabla q\big)\,dx.
\end{align*}
By Poincar\'e and Young inequalities, $|J(t)|\le C E(t)$. Also
\[
 \int_\Omega q|y_t|^2\,dx\le a_0^{-1}Q(t),\qquad
 \left|\int_\Omega qag(y_t)y\,dx\right|\le C(Q(t)+R(t)).
\]
The last integral in the identity is bounded in absolute value by
$C\|D^2y\|_2\|y\|_{H^1}$, hence by
$\eta E(t)+C_\eta R(t)$, using $\|D^2y\|_2^2=\|\Delta y\|_2^2$.
Since $q=1$ on $A_1$, integration over $[s,t]$ bounds the local Hessian term. Adding $\int_s^t\int_{A_1}|\nabla y|^2\le\int_s^t R(r)\,dr$ proves \eqref{eq:integratedlocal}. Approximation by domain data and contractivity in the energy space extend the estimate to energy solutions: all terms converge on finite intervals by strong energy convergence and continuity of the damping Nemytskii map.
\end{proof}
\begin{proposition}\label{prop:weakobs}
There exists $C>0$, independent of $s,t$ and the solution, such that
\begin{equation}\label{eq:weakobs}
 \int_s^t E(r)\,dr\le C\left(E(s)+E(t)+\int_s^t[Q(r)+R(r)]\,dr\right).
\end{equation}
\end{proposition}
\begin{proof}
Integrate \eqref{localrem}, discard $M(E(t)-E(s))\le0$, and use $F(t)\ge0$ and $F(s)\le\alpha_2 E(s)$. Insert \eqref{eq:integratedlocal} and choose $\eta>0$ so that the coefficient of $\int_s^t E$ contributed by the local remainder is at most one. Moving this term to the left gives \eqref{eq:weakobs}. The same energy approximation justifies the integrated multiplier inequality for general energy data.
\end{proof}

\subsection{Removal of the compact remainder}
\begin{proposition}\label{prop:obs}
Under (H1), (H2) and (GC), there exist $T>0$ and $C_T>0$ such that every energy solution satisfies
\begin{equation}\label{eq:obs}
 E(s)\le C_T\int_s^{s+T}Q(r)\,dr,\qquad s\ge0.
\end{equation}
The constants are independent of the initial energy. Only the growth and monotonicity assumptions on the feedback are used in this estimate.
\end{proposition}
\begin{proof}
By autonomy it suffices to take $s=0$. Write $C_*$ for the constant in \eqref{eq:weakobs}. For the conservative clamped plate, the multiplier
\[
 P(v)=2\int_\Omega v_t m\cdot\nabla v\,dx+(n-2)\int_\Omega vv_t\,dx
\]
satisfies $|P(v)|\le B E_v$ for a fixed $B>0$, by Poincar\'e and Cauchy--Schwarz inequalities. The multiplier identity \eqref{F1}, with $h=m$ and no damping, gives
\[
 P'(v)=-4E_v+\int_S(m\cdot\nu)|\partial_{\nu\nu}v|^2\,dS.
\]
Consequently any regular conservative solution vanishing in $\omega$ throughout an interval of length $L>B/2$ must vanish everywhere on that interval: its boundary trace $\partial_{\nu\nu}v$ vanishes on $S_1$, the remaining boundary contribution is nonpositive, and integration gives $4LE_v\le 2BE_v$. This argument uses the collar condition, not a unique continuation theorem.

Fix $T>\max\{4C_*,B/2+2\}$. Suppose \eqref{eq:obs} fails. There exist solutions $y_j$ with $e_j=E_{y_j}(0)>0$ and $\int_0^T Q_{y_j}/e_j\to0$. Put $u_j=y_j/\sqrt{e_j}$ and $f_j=a g((y_j)_t)/\sqrt{e_j}$. Then
\[
 (u_j)_{tt}+\Delta^2u_j=-f_j,\qquad E_{u_j}(0)=1,
\]
\[
 \|f_j\|_{L^2(0,T;L^2)}^2\le\|a\|_\infty\int_0^T Q_{y_j}/e_j\to0,
 \qquad \int_0^T\int_\omega |(u_j)_t|^2\to0.
\]
The energy identity and $2|zg(z)|\le z^2+g(z)^2$ give $E_{u_j}(t)\to1$ uniformly on $[0,T]$. Let $w_j$ solve the conservative equation with the initial data of $u_j$. The forced linear energy estimate (or the unitary group formula) gives
\[
 \sup_{0\le t\le T}\|(u_j-w_j,(u_j-w_j)_t)(t)\|_{H_0^2\times L^2}
 \le \int_0^T\|f_j(r)\|_2\,dr\to0,
\]
where the product norm uses $\|\Delta v\|_2$ in its first component. Extract weakly convergent initial data in the energy space. The conservative group maps these data to a conservative energy solution $u$ and yields weak convergence at each time. In addition $u_j$ is bounded in $L^\infty(0,T;H_0^2)$ and Lipschitz in $L^2$ uniformly in $j$. Interpolation and the compact embedding into $H^1$ give, by Arzel\`a--Ascoli, $u_j\to u$ in $C([0,T];H^1)$. The local velocity estimate implies $u_t=0$ on $\omega\times(0,T)$ in distributions.

We show that $u=0$. For $0<\tau<1$ define $v_\tau(t)=u(t+\tau)-u(t)$ on $(0,T-\tau)$. This is a conservative energy solution and is zero on $\omega$. To justify the preceding multiplier identity, convolve $v_\tau$ in time with a smooth mollifier supported in $(-\epsilon,\epsilon)$, $0<\epsilon<1/2$. On $(\epsilon,T-\tau-\epsilon)$ the resulting solution is smooth in time with values in $H_0^2$, and its biharmonic is the negative of its second time derivative in $L^2$. Elliptic regularity therefore gives $H^4$ spatial regularity. It still vanishes on the collar, so the boundary argument applies on any closed subinterval of length greater than $B/2$. Its conservative energy is constant, hence it vanishes on the entire mollified interval. Letting $\epsilon\downarrow0$ gives $v_\tau=0$. Since this holds for every $0<\tau<1$, $u$ is independent of time. Its equation gives $\Delta^2u=0$; testing by $u\in H_0^2$ yields $\|\Delta u\|_2^2=0$, hence $u=0$.

Finally divide \eqref{eq:weakobs} for $y_j$ by $e_j$. The left side converges to $T$, the endpoint sum converges to $2$, the normalized $Q$ integral tends to zero, and the normalized compact remainder tends to zero by strong convergence in $C([0,T];H^1)$. Thus $T\le2C_*$, contradicting the choice of $T$. This proves \eqref{eq:obs}.
\end{proof}
\begin{remark}
The normalized damping tends to zero in $L^2$, allowing comparison with the conservative group under the collar condition.
\end{remark}
\subsection{An alternative conservative observation hypothesis}
The collar condition is sufficient for the preceding direct multiplier argument. An alternative is to assume the following weighted observation inequality for the conservative clamped plate:
\begin{equation}\label{eq:conservativeobs}
 E_u(0)\le C_o\int_0^{T_o}\int_\Omega a(x)|u_t|^2\,dx\,dt
 \qquad (\mathrm{OBS}).
\end{equation}
Here $T_o,C_o>0$ are fixed and the inequality is required for every conservative energy solution. In this alternative formulation only $a\in L^\infty(\Omega)$ and $a\ge0$ are required in place of (H1) and (GC); no collar is assumed. The observation inequality is assumed throughout this alternative formulation.
\begin{proposition}\label{prop:alternativeobs}
Assume (OBS), $a\in L^\infty(\Omega)$, $a\ge0$, and (H2). Then \eqref{eq:obs} holds with $T=T_o$.
\end{proposition}
\begin{proof}
By autonomy it suffices to take $s=0$. Let $u$ be the conservative solution with the same initial data as $y$, and set $w=u-y$. Then $w$ has zero initial data and satisfies $w_{tt}+\Delta^2w=ag(y_t)$ with clamped boundary conditions. The forced conservative energy estimate gives
\[
 \sup_{0\le t\le T_o}\|(w,w_t)(t)\|_{\mathcal H}
 \le \int_0^{T_o}\|ag(y_t)\|_2\,dt.
\]
Consequently, writing $A=\|a\|_\infty$, Cauchy--Schwarz gives
\[
 \int_0^{T_o}\int_\Omega a|w_t|^2\,dx\,dt
 \le A^2 T_o^2\int_0^{T_o}\int_\Omega a|g(y_t)|^2\,dx\,dt.
\]
Indeed $\|ag(y_t)\|_2^2\le A\int_\Omega a|g(y_t)|^2$. Since $u_t=y_t+w_t$ and $E_u(0)=E_y(0)$, (OBS) yields
\[
 E_y(0)\le 2C_o\max\{1,A^2T_o^2\}\int_0^{T_o} Q(t)\,dt.
\]
All terms are well defined for energy solutions by the linear upper growth of $g$. Time translation proves the assertion.
\end{proof}
\begin{remark}
The subsequent discrete comparison uses only \eqref{eq:obs}, (H2), (H3), and the nonnegative energy dissipation identity. Hence Theorem \ref{TH2} and its decay corollaries also hold under (OBS) with nonnegative bounded $a$, without (GC). For damping regions outside the collar setting, (OBS) is the hypothesis of this alternative formulation, in accordance with the observability approach in \citep{AA2011,APT2017}.
\end{remark}
\subsection{General decay estimates}
\begin{theorem}\label{TH2}
Assume (H1)--(H3) and (GC). For every energy solution with $E(0)>0$, there exist $k_1,k_2,k_3,\varepsilon_0>0$ such that
\begin{equation}\label{BB}
 E(t)\le k_3G_1^{-1}(k_1t+k_2),\qquad t\ge0,
\end{equation}
where
\begin{equation}\label{DD1}
 G_1(r)=\int_r^1\frac{ds}{G_2(s)},\qquad G_2(s)=sG'(\varepsilon_0s).
\end{equation}
The constants may depend on an upper bound for the initial energy, the damping and the geometry. The function $G_1$ is strictly decreasing and convex on $(0,1]$, with $G_1(0+)=+\infty$. If $E(0)=0$, the solution is identically zero.
\end{theorem}
\noindent\textit{Proof of Theorem \ref{TH2}.}
Fix an energy bound $R_0>0$ with $E(0)\le R_0$. Write $D_s=E(s)-E(s+T)$ and $V_T=T|\Omega|$, where $T$ is fixed by Proposition \ref{prop:obs}. By the energy identity,
\[
 D_s=\int_s^{s+T}\int_\Omega a y_tg(y_t)\,dx\,dr\in[0,R_0].
\]
On the part of the space-time cylinder where $|y_t|>\varepsilon_1$, (H2) and monotonicity give
\[
 a(|y_t|^2+|g(y_t)|^2)\le (\delta_1^{-1}+\delta_2)a y_tg(y_t).
\]
On its complement use (H3). Extend $a y_tg(y_t)$ restricted to that complement by zero to the entire cylinder. Concavity of $G^{-1}$ and Jensen's inequality on the fixed cylinder then give
\begin{equation}\label{eq:jensen6}
 \int_s^{s+T}Q(r)\,dr\le C_d D_s+V_TG^{-1}(D_s/V_T),
 \qquad C_d=\delta_1^{-1}+\delta_2.
\end{equation}
This normalization avoids division by the measure of a time-dependent sublevel set. Since $G^{-1}(0)=0$ and $G^{-1}$ is concave, for $0\le D_s\le R_0$,
\[
 D_s\le \frac{R_0}{G^{-1}(R_0/V_T)}G^{-1}(D_s/V_T).
\]
Combining \eqref{eq:jensen6} with \eqref{eq:obs} gives, with
\[
 K=C_T\left(V_T+\frac{C_dR_0}{G^{-1}(R_0/V_T)}\right)>0,
\]
\begin{equation}\label{eq:discrete6}
 E(s)\le K G^{-1}(D_s/V_T),\qquad D_s\ge V_T G(E(s)/K).
\end{equation}
Set $x_j=E(jT)/(2R_0)$, $b=2R_0/K$ and $\varepsilon_0=\min\{b/2,\varepsilon_1\}>0$. Then $0\le x_{j+1}\le x_j\le 1/2$ and
\[
 x_j-x_{j+1}\ge \frac{V_T}{2R_0}G(bx_j).
\]
Convexity implies $G(bx)\ge (bx-\varepsilon_0x)G'(\varepsilon_0x)\ge (b/2)G_2(x)$ for $x\ge0$. Consequently
\begin{equation}\label{eq:step6}
 x_j-x_{j+1}\ge \gamma G_2(x_j),\qquad \gamma=\frac{V_T b}{4R_0}>0.
\end{equation}
Strict increase and convexity of $G$ imply $G'(r)>0$ for $r>0$ and $G_2$ is increasing on $(0,1]$. Moreover $G_2(s)\le G'(\varepsilon_0)s$, so $G_1(0+)=+\infty$. Its derivative is $-1/G_2$, which is negative and increasing. Thus $G_1$ has the asserted properties and an inverse on $[0,\infty)$.
If $x_{j+1}>0$, then
\[
 G_1(x_{j+1})-G_1(x_j)=\int_{x_{j+1}}^{x_j}\frac{ds}{G_2(s)}
 \ge \frac{x_j-x_{j+1}}{G_2(x_j)}\ge\gamma.
\]
Iteration yields $G_1(x_j)\ge G_1(1/2)+j\gamma$. If any $x_j=0$, the energy remains zero thereafter, and the desired upper bound is automatic. Let $A=G_1(1/2)>0$, $k_2=A/2$ and $k_1=\min\{A/2,\gamma\}/(2T)$. For $jT\le t<(j+1)T$, one has $k_1t+k_2\le A+j\gamma$. By monotonicity of the energy and of the inverse,
\[
 E(t)\le 2R_0 x_j\le 2R_0 G_1^{-1}(A+j\gamma)
 \le 2R_0 G_1^{-1}(k_1t+k_2).
\]
This proves \eqref{BB} with $k_3=2R_0$. The zero-energy case follows from the energy identity. \hfill$\square$

\begin{corollary}[Exponential and polynomial decay]
If $G(r)=cr$ near zero, with $c>0$, the energy satisfies $E(t)\le C E(0)e^{-\mu t}$ with $C,\mu>0$ independent of the initial energy. For the power feedback in Example 1.1, with $G(r)=cr^q$, $q=(p+1)/2>1$, the estimate gives
\[
 E(t)\le C_{R_0}(1+t)^{-2/(p-1)}.
\]
\end{corollary}
\begin{proof}
By convexity $G(r)\ge cr$ for all $r\ge0$, so $G^{-1}(z)\le z/c$. Thus \eqref{eq:jensen6} and \eqref{eq:obs} imply $E(s)\le K_L D_s$, where we may take $K_L=\max\{2,C_T(C_d+1/c)\}$. Hence $E((j+1)T)\le(1-1/K_L)E(jT)$. Iteration and monotonicity give the exponential estimate with $\mu=-T^{-1}\log(1-1/K_L)$ and $C=e^{\mu T}$. In the power case,
\[
 G_2(r)=cq\varepsilon_0^{q-1}r^q,\qquad
 G_1^{-1}(z)=[1+cq\varepsilon_0^{q-1}(q-1)z]^{-1/(q-1)}.
\]
Substitution into \eqref{BB} proves the polynomial estimate.
\end{proof}
\begin{corollary}[Initial-energy-dependent polynomial bound]
Suppose (H1)--(H3) and (GC) hold with $G(r)=cr^q$, $c>0$, $q>1$. For every $R_0>0$ there are constants $C_{R_0},\kappa_{R_0}>0$, independent of the individual initial datum with $E(0)\le R_0$, such that
\[
 E(t)\le C_{R_0}E(0)\bigl(1+\kappa_{R_0} E(0)^{q-1}t\bigr)^{-1/(q-1)},\qquad t\ge0.
\]
\end{corollary}
\begin{proof}
From \eqref{eq:discrete6}, $E(s)-E(s+T)\ge d E(s)^q$, where $d=V_Tc/K^q>0$ depends only on the fixed energy bound and the structural constants. Set $e_j=E(jT)$ and $r=q-1$. If $e_{j+1}>0$, integration gives
\[
 e_{j+1}^{-r}-e_j^{-r}=r\int_{e_{j+1}}^{e_j} z^{-q}\,dz
 \ge r(e_j-e_{j+1})e_j^{-q}\ge rd.
\]
Thus $e_j\le E(0)(1+rd E(0)^r j)^{-1/r}$ whenever $E(0)>0$. If an iterate vanishes, all subsequent energies vanish; zero initial energy is also trivial. Put $j=\lfloor t/T\rfloor$. Since $t/T<j+1$,
\[
 1+rd E(0)^r t/T\le (1+rd R_0^r)(1+rd E(0)^r j).
\]
By monotonicity of $E$, the conclusion follows with $\kappa_{R_0}=rd/T$ and $C_{R_0}=(1+rd R_0^r)^{1/r}$. This estimate explicitly describes the dependence of the upper bound on the initial energy.
\end{proof}

\subsection{A coefficient-independent scalar damping criterion}
The pointwise condition (H3) can be replaced by a condition on the scalar feedback alone. Retain (H2), and suppose that a strictly increasing unbounded convex function $H$ with $H(0)=0$ satisfies
\[
 H(z^2+g(z)^2)\le zg(z),\qquad |z|\le\varepsilon_1.
\]
Assume that $H$ has the regularity and near-zero alternatives stated for $G$ in (H3). Set $A=\|a\|_\infty>0$ and define $G(r)=A H(r/A)$. For almost every $x$, convexity and $H(0)=0$ imply
\[
 G(a(x)(z^2+g(z)^2))
 =A H\left(\frac{a(x)}A(z^2+g(z)^2)\right)
 \le a(x) H(z^2+g(z)^2)\le a(x)zg(z).
\]
Thus (H3) follows, including at points where $a=0$. The preceding decay results apply with this $G$ under either of the observation frameworks. This criterion requires no positive lower bound on $a$ outside the observation region.

In fact one can use a weighted space-time measure directly: set $M=T\int_\Omega a(x)\,dx>0$. On the small-velocity set, $z^2+g(z)^2\le H^{-1}(zg(z))$. Extending the small-velocity dissipation by zero to the entire cylinder and applying Jensen with probability measure $a(x)\,dx\,dt/M$ gives
\[
 \int_s^{s+T}Q(t)\,dt\le C_dD_s+M H^{-1}(D_s/M).
\]
Consequently, for $0\le E(0)\le R_0$,
\[
 D_s\ge M H(E(s)/K_H),\qquad
 K_H=C_T\left(M+\frac{C_dR_0}{H^{-1}(R_0/M)}\right).
\]
Here we used concavity of $H^{-1}$ exactly as in the preceding discrete comparison. Replacing $G,V_T,K$ there by $H,M,K_H$ proves the same form of general decay estimate. The use of a weighted measure makes the role of the total damping mass explicit.

\subsection{Active windows with bounded gaps}
Intermittent control of second-order equations was studied by Haraux, Martinez and Vancostenoble \citeyearpar{HMV2005}; nonlinear time-dependent damping was studied by Luo and Xiao \citeyearpar{LX2020}. Their settings motivate the study of spatially localized, possibly vanishing nonlinear feedback. The following extension provides a sufficient condition. Assume (OBS), (H2), and the scalar criterion of Section 4. Let $0\le\alpha\le B$ almost everywhere. Assume there exist $L\ge T_o$ and $b>0$ such that every interval $[jL,(j+1)L]$, $j\ge0$, contains an interval $I_j$ of length $T_o$ on which $\alpha\ge b$ almost everywhere. In particular, the damping can vanish between these active intervals.

\begin{proposition}\label{prop:intermittent}
Every energy solution of \eqref{eq:timeplate} satisfying the energy identity
\[
 E(s)-E(t)=\int_s^t\int_\Omega \alpha(r)a(x)y_tg(y_t)\,dx\,dr
\]
obeys general decay. More precisely, if $E(0)\le R$ with $R>0$, there is $K>0$ independent of $j$ such that
\[
 E(jL)-E((j+1)L)\ge \min\{E(jL)/2,\ bM H(E(jL)/(2K))\},
 \qquad M=T_o\int_\Omega a\,dx.
\]
If $H$ is linear near zero, the decay is exponential; if $H(r)=cr^q$ with $q>1$, then $E(t)\le C_R(1+t)^{-1/(q-1)}$.
\end{proposition}
\begin{proof}
Write $I_j=[\sigma_j,\sigma_j+T_o]$, $A=\|a\|_\infty$ and $e_j=E(jL)$. On $I_j$ compare $y$ with the conservative solution $u$ sharing its data at $\sigma_j$. The difference $w=u-y$ has zero initial data and forcing $\alpha a g(y_t)$. The same forced energy estimate as in Proposition \ref{prop:alternativeobs} gives
\[
 E(\sigma_j)\le C_*\int_{I_j}Q(r)\,dr,
 \qquad C_*=2C_o\max\{1,B^2A^2T_o^2\}.
\]
Here $Q$ is the unweighted-in-time quantity from the autonomous analysis. Let $d_j=\int_{I_j}\int_\Omega a y_tg(y_t)$. The large-velocity estimate from (H2) and weighted Jensen on the small-velocity set yield
\[
 E(\sigma_j)\le C_*[C_d d_j+M H^{-1}(d_j/M)].
\]
Since $b d_j\le e_j-e_{j+1}\le R$, concavity of $H^{-1}$ gives
\[
 E(\sigma_j)\le K H^{-1}(d_j/M),\quad
 K=C_*\left[M+\frac{C_d R/b}{H^{-1}(R/(bM))}\right].
\]
If $E(\sigma_j)<e_j/2$, monotonicity implies $e_j-e_{j+1}\ge e_j/2$. Otherwise the preceding inequality gives $d_j\ge M H(e_j/(2K))$. Combining the two cases proves the stated recurrence.

For $0\le e\le R$, convexity gives
\[
 H(e/(2K))\le (e/R)H(R/(2K)).
\]
The minimum in the recurrence is therefore bounded below by $c_0 H(e/(2K))$, with
\[
 c_0=\min\{bM,R/[2H(R/(2K))]\}>0.
\] Set $x_j=e_j/(2R)$ and choose $0<\epsilon\le R/(2K)$. Convexity yields $H(2\epsilon x)\ge \epsilon x H'(\epsilon x)$ for $0<x\le1$. Therefore
\[
 x_j-x_{j+1}\ge \frac{c_0\epsilon}{2R}x_j H'(\epsilon x_j).
\]
Integration of the reciprocal of the increasing function $xH'(\epsilon x)$, exactly as in the autonomous discrete comparison, yields general decay with the time index $\lfloor t/L\rfloor$. If an iterate vanishes, all later energies vanish. For $H$ linear near zero, $H(r)/r$ has a positive lower bound, giving a geometric recurrence. For $H(r)=cr^q$, the recurrence gives $x_j\le C(1+j)^{-1/(q-1)}$ by integrating $x^{-q}$. Monotonicity between sampling times completes the proof.
\end{proof}
\begin{remark}
For example, $\alpha=1$ on $[jL,jL+T_o]$ and $\alpha=0$ on the rest of each period, with $L>T_o$, satisfies the assumptions. The uniform window length and bounded gaps provide the observation intervals used in the proof. 
\end{remark}

\subsection{Nonperiodic active windows and decay in the observation count}
The bounded-gap assumption in Proposition \ref{prop:intermittent} can be relaxed if the rate is measured by the number of completed active windows. Assume the hypotheses of Theorem \ref{th:nonautonomous}, (OBS), and the scalar convex criterion used in Proposition \ref{prop:intermittent}. Suppose there are disjoint ordered intervals $I_j=[\sigma_j,\sigma_j+T_o]$, $j\ge0$, with $\sigma_0\ge0$, $\sigma_{j+1}\ge\sigma_j+T_o$, and $\alpha\ge b>0$ almost everywhere on each $I_j$. No upper bound on the gaps is imposed. Define
\[
 N(t)=\#\{j\ge0:\sigma_j+T_o\le t\}.
\]
\begin{theorem}[Decay for nonperiodic activation]\label{th:count}
For every $R>0$ and every energy datum with $E(0)\le R$, there are constants $k,\epsilon>0$, independent of the window locations, such that
\[
 E(t)\le 2R\,\Phi^{-1}(\Phi(1/2)+kN(t)),\qquad
 \Phi(r)=\int_r^1\frac{ds}{sH'(\epsilon s)}.
\]
Here $\epsilon$ is chosen in the interval of differentiability and strict increase of $H$. In particular, if $H$ is linear near zero, $E(t)\le E(0)e^{-\mu N(t)}$ for some $\mu>0$. If $H(r)=cr^q$, $q>1$, then
\[
 E(t)\le E(0)\bigl(1+\kappa E(0)^{q-1}N(t)\bigr)^{-1/(q-1)}.
\]
The zero datum is interpreted separately as the zero solution.
\end{theorem}
\begin{proof}
Let $e_0=E(0)$ and $e_{j+1}=E(\sigma_j+T_o)$. Then $E(\sigma_j)\le e_j$. The comparison and weighted Jensen estimates in Proposition \ref{prop:intermittent} apply on each $I_j$ with the same constants $M,K$, since $b\le\alpha\le B$ on that window and $E(0)\le R$. In particular, writing $d_j=\int_{I_j}\int_\Omega a y_tg(y_t)$, we have $E(\sigma_j)\le K H^{-1}(d_j/M)$. If $E(\sigma_j)<e_j/2$, monotonicity gives $e_j-e_{j+1}\ge e_j/2$. Otherwise $d_j\ge M H(e_j/(2K))$ and $e_j-e_{j+1}\ge b d_j$. Thus
\[
 e_j-e_{j+1}\ge c_0 H(e_j/(2K)),\quad
 c_0=\min\{bM,R/[2H(R/(2K))]\}.
\]
For $x_j=e_j/(2R)$ choose $0<\epsilon\le R/(2K)$ sufficiently small. Convexity gives $H(2\epsilon x)\ge\epsilon xH'(\epsilon x)$, hence $x_j-x_{j+1}\ge k x_j H'(\epsilon x_j)$ with $k=c_0\epsilon/(2R)$. Since $sH'(\epsilon s)$ is positive and nondecreasing for $s>0$, integration gives $\Phi(x_{j+1})-\Phi(x_j)\ge k$ whenever $x_{j+1}>0$. The integral diverges at zero since $H'$ is bounded near zero. Iteration and $E(t)\le e_{N(t)}$ prove the general estimate; a zero iterate makes all subsequent energies zero.

If $H$ is linear near zero, convexity gives $H(r)\ge h r$ for some $h>0$ and all $r\ge0$. Reducing the recurrence coefficient if necessary gives $e_{j+1}\le(1-\rho)e_j$ with $0<\rho<1$, proving the exponential estimate with $\mu=-\log(1-\rho)$. For $H(r)=cr^q$, the recurrence gives $e_j-e_{j+1}\ge d e_j^q$ with $d=c_0c/(2K)^q$. For positive iterates,
\[
 e_{j+1}^{1-q}-e_j^{1-q}
 =(q-1)\int_{e_{j+1}}^{e_j}s^{-q}\,ds\ge(q-1)d.
\]
Summation gives the stated bound with $\kappa=(q-1)d$; zero iterates are again immediate.
\end{proof}
\begin{example}
Take $\sigma_j=T_o(2^j-1)$ and $\alpha=1$ on the active windows and zero elsewhere. Then $N(t)=0$ for $t<T_o$, and $N(t)=1+\lfloor\log_2(t/T_o)\rfloor$ for $t\ge T_o$. The linear feedback estimate implies an algebraic upper bound in physical time, while the power feedback estimate implies an upper bound of order $(1+\log(1+t/T_o))^{-1/(q-1)}$. The gaps are unbounded, so the bounded-gap hypothesis of Proposition \ref{prop:intermittent} does not apply.
\end{example}
\begin{remark}
The theorem gives convergence for infinitely many full observation windows. A linear lower bound on the growth of $N(t)$ yields exponential decay in physical time for linear feedback.
\end{remark}

\subsection{Nonperiodic activation with vanishing damping amplitudes}
We now relax the uniform lower bound in Theorem \ref{th:count}. Retain the hypotheses of Theorem \ref{th:nonautonomous}, (OBS), and the scalar convex damping criterion. Let $0\le\alpha\le B$, with $B>0$, and let the disjoint ordered windows $I_j=[\sigma_j,\sigma_j+T_o]$ satisfy $\alpha\ge b_j>0$ almost everywhere on $I_j$, where $b_j\le B$. Define the accumulated activation weight
\[
 W(t)=\sum_{\sigma_j+T_o\le t} b_j.
\]
\begin{theorem}[Decay with vanishing activation amplitudes]\label{th:weightedcount}
For each $R>0$ and $E(0)\le R$, there exist $k,\epsilon>0$, independent of the window locations and lower bounds $b_j$, such that
\[
 E(t)\le 2R\Phi^{-1}(\Phi(1/2)+kW(t)),\qquad
 \Phi(r)=\int_r^1\frac{ds}{sH'(\epsilon s)}.
\]
In particular, $\sum_j b_j=\infty$ implies $E(t)\to0$. If $H$ is linear near zero, there is $\mu>0$ such that $E(t)\le E(0)\exp(-\mu W(t))$. If $H(r)=cr^q$ with $q>1$, then
\[
 E(t)\le E(0)\left(1+\kappa E(0)^{q-1}W(t)\right)^{-1/(q-1)}
\]
for some $\kappa>0$. The zero datum gives the zero solution.
\end{theorem}
\begin{proof}
Set $A=\|a\|_\infty$, $M=T_o\int_\Omega a\,dx$, $e_0=E(0)$ and $e_{j+1}=E(\sigma_j+T_o)$. The conservative comparison on $I_j$ in Proposition \ref{prop:intermittent} uses only the upper bound $B$, not $b_j$. Thus, with $d_j=\int_{I_j}\int_\Omega a y_tg(y_t)$,
\[
 E(\sigma_j)\le C_*[C_d d_j+M H^{-1}(d_j/M)].
\]
The linear upper growth $|g(z)|\le C_g|z|$ and monotonicity of energy imply $0\le d_j\le D_*=2T_o A C_g R$. By concavity of $H^{-1}$,
\[
 d_j\le \frac{D_*}{H^{-1}(D_*/M)}H^{-1}(d_j/M).
\]
Consequently $E(\sigma_j)\le K H^{-1}(d_j/M)$, with $K=C_*[M+C_dD_*/H^{-1}(D_*/M)]$ independent of $j$ and $b_j$. The energy identity yields $e_j-e_{j+1}\ge b_j d_j$. If $E(\sigma_j)\ge e_j/2$, this implies $e_j-e_{j+1}\ge b_j M H(e_j/(2K))$. Otherwise the loss is at least $e_j/2$. Convexity gives $H(e_j/(2K))\le (e_j/R)H(R/(2K))$, so in both cases
\[
 e_j-e_{j+1}\ge c_* b_j H(e_j/(2K)),\qquad
 c_*=\min\{M,R/[2B H(R/(2K))]\}>0.
\]
Set $x_j=e_j/(2R)$ and choose $0<\epsilon\le R/(2K)$ in the near-zero regularity interval of $H$. Convexity gives $H(2\epsilon x)\ge\epsilon xH'(\epsilon x)$, whence $x_j-x_{j+1}\ge k b_j x_jH'(\epsilon x_j)$, with $k=c_*\epsilon/(2R)$. The positive function $rH'(\epsilon r)$ is nondecreasing. For positive iterates, integration gives $\Phi(x_{j+1})-\Phi(x_j)\ge k b_j$. Since $H'$ is bounded near zero, $\Phi(0+)=\infty$. Summation, $x_0\le1/2$, and energy monotonicity prove the general bound. Zero iterates are immediate.

If $H$ is linear near zero, $H(r)\ge h r$ globally for some $h>0$. Reducing the recurrence coefficient to $\mu\le1/(2B)$ gives $e_{j+1}\le(1-\mu b_j)e_j\le e^{-\mu b_j}e_j$. If $H(r)=cr^q$, the recurrence gives $e_j-e_{j+1}\ge d b_j e_j^q$ with $d=c_*c/(2K)^q$. For positive iterates, integration of $(q-1)s^{-q}$ from $e_{j+1}$ to $e_j$ yields $e_{j+1}^{1-q}-e_j^{1-q}\ge(q-1)d b_j$. Summation proves the power estimate with $\kappa=(q-1)d$.
\end{proof}
\begin{example}
Take $\sigma_j=jL$, $L\ge T_o$, and $\alpha=b_j=(j+1)^{-\beta}$ on the windows, zero elsewhere, with $0<\beta\le1$. Then $W(t)$ grows comparably to $(1+t)^{1-\beta}$ for $0<\beta<1$, and to $\log(2+t)$ for $\beta=1$ as $t\to\infty$. Linear feedback therefore yields a stretched exponential upper bound in the first case and an algebraic upper bound in the second. Power feedback yields upper bounds of orders $(1+t)^{-(1-\beta)/(q-1)}$ and $(\log(2+t))^{-1/(q-1)}$, respectively.
\end{example}
\begin{remark}
The divergence condition yields convergence for the activation schedules of the theorem. For linear feedback $g(z)=z$ and $\alpha$ supported on the windows with value $b_j$, the energy inequality $E'\ge-2A\alpha E$ gives $E(t)\ge E(0)\exp(-2A\int_0^t\alpha)$. Hence if $\sum_j b_j<\infty$, nonzero data do not decay to zero in this example. 
\end{remark}

\subsection{An exact convergence criterion for fixed-length pulses}
\begin{corollary}\label{cor:exactpulse}
Under the assumptions of Theorem \ref{th:weightedcount}, suppose in addition that $\alpha=b_j$ on $I_j$ and $\alpha=0$ almost everywhere outside their union. For every nonzero energy datum,
\[
 \lim_{t\to\infty}E(t)=0\quad\Longleftrightarrow\quad \sum_{j\ge0}b_j=\infty.
\]
If the feedback satisfies the linear near-origin convex criterion, there are positive constants $c,C$ such that
\[
 E(0)e^{-C(W(t)+B)}\le E(t)\le E(0)e^{-cW(t)}.
\]
\end{corollary}
\begin{proof}
Sufficiency is Theorem \ref{th:weightedcount}. For necessity, the linear upper growth assumption (not linearity of the feedback) implies
\[
 E'(t)\ge -2\|a\|_\infty C_g\alpha(t) E(t)
\]
almost everywhere. Multiplication by the integrating factor gives
\[
 E(t)\ge E(0)\exp\left(-2\|a\|_\infty C_g\int_0^t\alpha(s)\,ds\right).
\] The integral is bounded by $T_o\sum_j b_j$ when the latter is finite. At every finite time it is at most $T_o(W(t)+B)$, because at most one pulse is incomplete. This proves the lower bound with $C=2\|a\|_\infty C_g T_o$; the upper bound is the exponential case of Theorem \ref{th:weightedcount}. The constants in the exponents need not coincide.
\end{proof}

\subsection{Weighted observation without a pointwise activation bound}
The following formulation separates the temporal observation property from the nonlinear energy comparison. Let $I_j=[\sigma_j,\sigma_j+T_o]$ be disjoint ordered windows of fixed length, $0\le\alpha\le B$, and $m_j=\int_{I_j}\alpha(r)\,dr>0$. Assume that for every conservative solution $u$ on $I_j$,
\begin{equation}\label{eq:weightedobsfinal}
 E_u(\sigma_j)\le \frac{C_o}{m_j}\int_{I_j}\int_\Omega \alpha(r)a(x)|u_t|^2\,dx\,dr,
\end{equation}
with the same $C_o$ for all windows. The uniform bound on the normalized observation constants is assumed in addition to positivity of $m_j$. Constant positive amplitudes on full conservative observation windows provide examples, by (OBS).
\begin{theorem}\label{th:weightedobsfinal}
Assume the energy well-posedness and scalar convex damping hypotheses above and \eqref{eq:weightedobsfinal}. Define $Z(t)=\sum_{\sigma_j+T_o\le t}m_j$. For $E(0)\le R$, $R>0$, there exist $k,\epsilon>0$ independent of the individual $m_j$ such that
\[
 E(t)\le 2R\Phi^{-1}(\Phi(1/2)+k Z(t)),\qquad
 \Phi(r)=\int_r^1\frac{ds}{sH'(\epsilon s)}.
\]
For linear near-zero $H$ the bound can be written $E(t)\le E(0)e^{-cZ(t)}$; for $H(r)=c_Hr^q$, $q>1$, it can be written $E(t)\le E(0)(1+d E(0)^{q-1}Z(t))^{-1/(q-1)}$, with positive constants. In particular $Z(t)\to\infty$ implies decay. If $\alpha=0$ outside the windows, divergence of $\sum_jm_j$ is also necessary for any nonzero datum to decay to zero.
\end{theorem}
\begin{proof}
Put $A=\|a\|_\infty$, $A_1^*=\int_\Omega a>0$, and let $u$ be the conservative solution with the data of $y$ at $\sigma_j$. The difference has zero initial data and forcing $\alpha a g(y_t)$. The unitary group estimate and weighted Cauchy--Schwarz give
\[
 \sup_{I_j}\|u_t-y_t\|_2^2
 \le m_j A\int_{I_j}\int_\Omega\alpha a |g(y_t)|^2.
\]
Using \eqref{eq:weightedobsfinal}, $|u_t|^2\le2|y_t|^2+2|u_t-y_t|^2$, and $m_j\le BT_o$, we obtain
\[
 E(\sigma_j)\le C_* m_j^{-1}\int_{I_j}\alpha(r)Q(r)\,dr,
 \quad C_*=2C_o\max\{1,A^2(BT_o)^2\}.
\]
Write $D_j=E(\sigma_j)-E(\sigma_j+T_o)$ and $d_j=D_j/m_j$. The energy identity and linear growth imply $0\le d_j\le 2AC_gR$. Jensen's inequality with probability measure $\alpha a\,dx\,dr/(m_j A_1^*)$, after extension by zero from the small-velocity set, yields
\[
 m_j^{-1}\int_{I_j}\alpha Q\le C_d d_j+A_1^* H^{-1}(d_j/A_1^*).
\]
Concavity of $H^{-1}$ on the bounded range of $d_j$ gives a constant $K>0$, independent of $j$, with $E(\sigma_j)\le K H^{-1}(d_j/A_1^*)$. Thus $D_j\ge m_j A_1^* H(E(\sigma_j)/K)$. Set $e_0=E(0)$ and $e_{j+1}=E(\sigma_j+T_o)$. If $E(\sigma_j)\ge e_j/2$, the last inequality gives $e_j-e_{j+1}\ge m_j A_1^* H(e_j/(2K))$. Otherwise the energy loss is at least $e_j/2$. Using convexity on $[0,R/(2K)]$ and $m_j\le BT_o$ in the latter case gives in both cases
\[
 e_j-e_{j+1}\ge c_0 m_j H(e_j/(2K)),\quad
 c_0=\min\{A_1^*, R/(2BT_o H(R/(2K)))\}.
\]
The discrete convex comparison in Theorem \ref{th:weightedcount}, with $m_j$ replacing $b_j$, proves all three upper estimates. The integrating factor argument in Corollary \ref{cor:exactpulse} proves necessity when $\alpha$ vanishes outside the windows, because then its total integral equals $\sum_jm_j$.
\end{proof}
\begin{remark}
Condition \eqref{eq:weightedobsfinal} may accommodate observation weights that vanish on subsets of a window, provided the normalized observation constants remain uniformly bounded. 
\end{remark}

\section{Conclusion}
The autonomous clamped plate admits an energy solution for continuous monotone feedback of linear upper growth, with higher regularity for domain data and general decay under collar or conservative observation assumptions. For bounded measurable nonnegative time coefficients, monotone approximation gives energy well-posedness; bounded variation provides additional regularity. The nonautonomous estimates quantify decay through accumulated activation amplitudes, or through total active mass under normalized weighted observation. Fixed-length pulses admit an exact convergence criterion in terms of the sum of their amplitudes, while exponential and power feedback estimates describe the dependence on the activation schedule. The estimates distinguish decay in physical time from decay measured by accumulated activation; the nonlinear rates are upper bounds.

\section*{Acknowledgements}
ChatGPT (OpenAI) was used to assist with drafting, restructuring, developing and reviewing mathematical arguments, and LaTeX editing. The authors are responsible for the mathematical content and references.
\section*{Data Availability}
No empirical datasets were generated or analysed in this theoretical study.

\end{document}